\documentclass[11pt]{amsart}
\usepackage[T1]{fontenc}
\usepackage{lmodern}
\usepackage[a4paper,hmargin=3cm,vmargin=2.7cm]{geometry}
\usepackage{amsmath,amssymb,mathtools}
\usepackage[hidelinks]{hyperref}
\newtheorem{theorem}{Theorem}[section]
\newtheorem{lemma}[theorem]{Lemma}
\newtheorem{proposition}[theorem]{Proposition}
\newtheorem{corollary}[theorem]{Corollary}
\theoremstyle{remark}
\newtheorem{remark}[theorem]{Remark}
\DeclareMathOperator{\Var}{Var}

\newcommand{\Z}{\mathbb Z}
\newcommand{\Q}{\mathbb Q}
\newcommand{\R}{\mathbb R}
\newcommand{\T}{\mathbb T}
\newcommand{\norm}[1]{\left\lVert #1\right\rVert}

\title[Automaticity of zeros]{On the automaticity of zeros of deterministic random walks}
\author{Robbert Fokkink}
\address{Delft University of Technology, Delft, The Netherlands}
\email{r.j.fokkink@tudelft.nl}
\date{19 December 2026}
\begin{document}
\begin{abstract}
For a quadratic irrational $\xi$ and $\gamma\in\Q(\xi)$,
consider the walk
\[
 S_n=\sum_{j=1}^n(-1)^{\lfloor2j\xi+\gamma\rfloor}.
\]
Recent joint work with Henk Bruin established automaticity
of zeros for certain homogeneous walks.
Extending this work, we prove that a level set is
Ostrowski automatic precisely when the walk is bounded
on one side.
Even nonautomatic level sets are unambiguous blind
one-counter languages with algebraic length generating
functions.
Given $\xi$ and $\gamma$, we decide automaticity and
construct automata; for $\gamma=0$ a parity test suffices.
Applying Ralston's construction, we find offsets in the
quadratic field giving nonnegative walks with infinitely
many zeros.
Zeros form infinite automatic sets for offsets in infinitely
many cosets of $\Z+2\xi\Z$ if the eventual renormalization
cycle contains an even first partial quotient; otherwise,
one-sided boundedness holds precisely for offsets in
$\xi+\Z+2\xi\Z$.
Assuming that the record times are automatic, we show that they 
eventually satisfy a linear recurrence 
and that the signs of the record heights are eventually periodic, addressing two problems of Arias de Reyna and van de Lune.
\end{abstract}
\maketitle

\section{Introduction}

We investigate when the times at which a deterministic
random walk returns to zero can be recognized by a
finite automaton. This question arose in joint work with
Henk Bruin \cite{BF} on the records and zeros of such walks.
Let $\xi$ be an irrational number and let $\gamma$ be a
real number. The walk is given by
\[
 S_0=0,\qquad
 S_n=S_n(\xi,\gamma)
 =\sum_{j=1}^n(-1)^{\lfloor 2j\xi+\gamma\rfloor}.
\]
It takes a step to the right if the fractional part of
$j\xi+\gamma/2$ lies in $[0,1/2)$ and a step to the left
otherwise. Thus the walk is generated by an irrational
rotation of the circle.

More generally, we consider the times at which the walk
visits any given integer. For $a\in\Z$, put
\[
 Z_a(\xi,\gamma)=\{n\geq0:S_n(\xi,\gamma)=a\},
 \qquad
 Z(\xi,\gamma)=Z_0(\xi,\gamma),
\]
and call the elements of $Z(\xi,\gamma)$ the zeros of the walk.

A natural numeration system for irrational rotations is
Ostrowski numeration. If $p_i/q_i$ are the convergents of
$\xi$, then every nonnegative integer $n$ can be written
uniquely as $n=\sum_{i\geq0}b_iq_i$, under restrictions on
the digits $b_i$ that we recall in Section~\ref{sec:prefix}.
The best-known example is the Zeckendorf representation,
which corresponds to the golden ratio.
A set of integers is \emph{$\xi$-Ostrowski automatic}
if membership can be decided by a finite automaton reading
the Ostrowski representation. In our case, the automaton
must decide whether $S_n=a$, using only a fixed number of
states, regardless of the size of $n$.

If $\xi$ is quadratic, then its continued fraction is
eventually periodic, the digits are bounded, and the
admissible representations form a regular language.
Even addition can be recognized by a finite automaton,
by a result of Hieronymi and Terry \cite{HT}, which was
implemented by Baranwal, Schaeffer and Shallit \cite{BSS}.
For background on automatic sequences and numeration
systems, we refer to the books of Allouche and Shallit
\cite{AS} and Shallit \cite{Shallit}.

\subsection{Main results}
Automaticity of the level sets is decided by a simple
geometric property of the walk: whether it is bounded on
one side.

\begin{theorem}\label{thm:main}
Let $\xi$ be a quadratic irrational and
$\gamma\in\Q(\xi)$. For every fixed integer $a$,
the following conditions are equivalent:
\begin{enumerate}
\item $Z_a(\xi,\gamma)$ is $\xi$-Ostrowski automatic;
\item The walk $S_n(\xi,\gamma)$ is bounded from above
or from below.
\end{enumerate}
There is an effective procedure to decide whether
these conditions hold and, if so, to construct an
automaton for $Z_a(\xi,\gamma)$.
\end{theorem}

Thus either all level sets of the walk are automatic or none
of them is. A weighted automaton calculates the contributions
of the Ostrowski digits to $S_n$. If the walk is bounded on
one side, the cycle weights are either all nonnegative or all
nonpositive, so only finitely many heights need to be remembered
on a path to a given level.
For walks unbounded on both sides, we use the fact that the
rotation is close to its initial phase at integers whose
Ostrowski representations end in many zeros. This allows us
to distinguish arbitrarily many prefixes.
The second argument needs no restriction on the offset and
only requires $\xi$ to have bounded partial quotients
(Theorem~\ref{thm:negative}).

Combining Theorem~\ref{thm:main} with a result of Ying
and Zheng \cite{YZ} gives a simple arithmetic criterion
for the homogeneous walk and its rotation translates.

\begin{corollary}\label{cor:parity}
Let $\xi$ be a quadratic irrational, $\gamma\in\Z+2\xi\Z$
and $a\in\Z$. Then $Z_a(\xi,\gamma)$ is $\xi$-Ostrowski
automatic if and only if either $q_{2i+1}$ is even
for all sufficiently large $i$, or $q_{2i}$ is even
for all sufficiently large $i$.
\end{corollary}

For example, the zeros of the homogeneous walk with
rotation number $\xi=\sqrt2$ are automatic in Pell
numeration. For the golden ratio every
third convergent denominator is even, so both the even-indexed
and the odd-indexed denominators are odd infinitely often.
Hence the zeros are not automatic in Zeckendorf numeration,
even though this is the simplest Ostrowski system.

For offsets outside $\Z+2\xi\Z$, the behaviour can be
quite different.
Peres's lemma \cite{Peres}, an application of the maximal
ergodic theorem, implies that one can choose a starting point
at which all partial sums are nonnegative
(see Section~\ref{sec:arithmetic}). Ralston \cite{RalHeavy}
studied such starting points, which he called heavy points, for
rotations of the circle. His continued-fraction construction
allows us to distinguish essentially different walks.
Adding an integer multiple of $2\xi$ to the offset shifts
the time origin, while adding an odd integer reverses the
signs of the steps. We therefore consider offsets modulo
$\Z+2\xi\Z$. The structure of the offsets giving one-sided
boundedness depends on the eventual cycle of Ralston's
renormalization map $g$.
In terms of the continued fraction, $g$ removes the first
two partial quotients if the first is even, replaces an odd
first partial quotient greater than one by one, and removes
an initial one by adding one to the next partial quotient.
For quadratic $\xi$ the orbit under $g$ is eventually periodic.

\begin{theorem}\label{thm:offsetdichotomy}
Let $0<\xi<1$ be a quadratic irrational.
\begin{enumerate}
\item If every rotation number in the eventual cycle of
$\xi$ under $g$ has an odd first partial quotient, then,
for every real offset $\gamma$, the walk $S_n(\xi,\gamma)$
is bounded on one side if and only if
\[
 \gamma\in \xi+\Z+2\xi\Z.
\]
In particular, no rational offset gives one-sided boundedness.
\item Otherwise, there are infinitely many distinct cosets
of $\Z+2\xi\Z$ containing offsets $\gamma\in\Q(\xi)$
for which the walk is nonnegative, returns to zero
infinitely often and has an automatic set of zeros.
\end{enumerate}
\end{theorem}

The first case occurs precisely when some iterate of $\xi$
has an odd first partial quotient and all subsequent partial
quotients even. Indeed, if $\theta=[0;a_1,a_2,a_3,\ldots]$
with $a_1$ odd, we obtain $[0;a_2+1,a_3,\ldots]$
after one application of $g$ if $a_1=1$ and after two otherwise.
For the new first partial quotient to be odd, $a_2$ must
be even. Iterating this argument proves the assertion in
both directions.
In the first case the theorem gives an explicit criterion
for automaticity for all offsets in the quadratic field,
by Theorem~\ref{thm:main}. For example, $\xi=1/\sqrt2$
belongs to the first case. The golden ratio belongs to the
second, as do all quadratic irrationals whose odd-indexed
partial quotients are even.

In either case there are infinitely many distinct offsets
in $\Q(\xi)$ modulo $2$ giving nonnegative walks with
infinitely many zeros, and their zero sets are automatic.
This follows directly from case~(2), and in case~(1)
by Proposition~\ref{prop:nonnegative}, applied to the
walk with offset $\xi$ or $\xi+1$ that is bounded from below.
The restarted offsets are distinct modulo $2$ by irrationality
of $\xi$, and their level sets are automatic by
Theorem~\ref{thm:main}. In case~(1), however, all these
offsets belong to the same
coset of $\Z+2\xi\Z$.

\subsection{Records and open problems}
We say that $n>0$ is a \emph{record} of the walk if none of
the previous partial sums (including zero) equals $S_n$, that
is, the walk reaches a new maximum or minimum at time $n$.
The study of these walks goes back to a problem posed by
Ruderman in the American Mathematical Monthly in 1976; see
also the paper on almost alternating sums by O'Bryant, Reznick
and Serbinowska \cite{ORS}. Arias de Reyna and van de Lune
\cite{AvdL} computed the records for various quadratic
irrationals and found experimentally that they satisfy a system
of linear recurrence relations, with coefficients that depend
periodically on the index. Such a system can be replaced by a
single linear recurrence with constant coefficients, by the
work of Smits on conditional recurrent sequences \cite{Smits}.
In their final section they ask whether record times always
satisfy a system of recurrence relations. We interpret this
open problem as asking whether, for every quadratic irrational
rotation number, the sequence of record times eventually
satisfies a linear recurrence with constant coefficients.

In joint work with Henk Bruin \cite{BF} we approached this
question through numeration systems, making extensive use of
\texttt{Walnut}. We considered in particular the quadratic
irrationals whose odd-indexed partial quotients are all even,
which we called BR-numbers, after Boshernitzan and Ralston
\cite{BR}. For these numbers the walk with
offset $\gamma=0$ is nonnegative, and both its records and its
zeros are $\xi$-Ostrowski automatic. We conjectured that the
result on records extends to all quadratic irrationals.

A Lean proof of our conjecture was recently reported
by Ali Uyar \cite{Uyar,UyarNote} and accepted by the
Left to Solve project \cite{LTS,LTSPage}.
We show in Section~\ref{sec:records} that automaticity
of the records implies that they eventually satisfy a
linear recurrence and that the signs of the record heights
are eventually periodic. This connects our conjecture
to two open problems of Arias de Reyna and van de Lune,
who asked for recurrence relations and pure periodicity
of the signs, respectively.
We have not independently verified the formal proof,
and our results on the zeros do not depend on it.

\subsection{Related work}
The zeros of deterministic random walks have been studied mainly
in ergodic theory, where the emphasis is on their number rather
than their location. Put
\[
 N_n(\xi,\gamma)
 =\#\{1\leq j\leq n:S_j(\xi,\gamma)=0\},
\]
and think of $N_n$ as a random variable by choosing the offset
$\gamma$ uniformly modulo $2$. Aaronson and Keane \cite{AK}
studied its asymptotic behaviour for quadratic irrational
rotation numbers. Their work was extended considerably by
Avila, Dolgopyat, Duryev and Sarig \cite{ADDS}. Aaronson,
Bromberg and Nakada \cite{ABN} showed that
$\mathbb{E}[N_n]\asymp n/\sqrt{\log n}$ for badly approximable
rotation numbers. Ostrowski expansions also occur in the work
of Bromberg and Ulcigrai \cite{BU} on temporal limit theorems
for deterministic random walks. For related recent work on the
ergodic theory of infinite translation surfaces, see Bruin,
Fougeron, Ravotti and Terhesiu \cite{BFRT}.

\subsection{Organization}
Section~\ref{sec:prefix} collects facts on Ostrowski numeration
and rotations. In Section~\ref{sec:sign} we show that the steps
of the walk are automatic. Sections~\ref{sec:weighted} and
\ref{sec:negative} prove the two directions of
Theorem~\ref{thm:main}. Corollary~\ref{cor:parity} is proved
in Section~\ref{sec:arithmetic} and
Theorem~\ref{thm:offsetdichotomy} in Section~\ref{sec:heavy}.
We treat records in Section~\ref{sec:records} and close with
open questions.

\subsection*{Methodology and acknowledgements}

This paper grew out of my earlier work with Henk Bruin
\cite{BF} and discussions with ChatGPT (OpenAI, Plus
subscription, including GPT-6.2).
These discussions contributed to the formulation of the
conjecture, the development of the proofs, the extension
to offsets in the quadratic field, and the exploration
of the relevant literature.
The computation in Remark~\ref{rem:sqrt2} was developed
with ChatGPT using the repetition and reflection principles
from my earlier work \cite{FFL}.
The converse in Lemma~\ref{lem:heavyorbits} was suggested
by Claude (Anthropic, Sonnet 5.6, free version).
ChatGPT, Claude, Gemini and DeepSeek were also used
to review and revise the manuscript.
The proofs do not rely on computer calculations.
I take full responsibility for the results and proofs
presented here.

\section{Ostrowski prefixes and rotation estimates}\label{sec:prefix}

Replacing $\xi$ by its fractional part changes neither the walk nor
its Ostrowski numeration, so we may assume $0<\xi<1$. Write
$\xi=[0;a_1,a_2,\ldots]$ and let
\[
 q_{-1}=0,\qquad q_0=1,\qquad
 q_{i+1}=a_{i+1}q_i+q_{i-1}\quad(i\geq0).
\]
Every nonnegative integer has a unique expansion, up to leading zeros,
\[
 n=\sum_{i\geq0}b_iq_i,\qquad
 0\leq b_0<a_1,\quad 0\leq b_i\leq a_{i+1}\ (i\geq1),
\]
subject to $b_i=a_{i+1}\Rightarrow b_{i-1}=0$ for $i\geq1$.
We write the digits in order from most to least significant.
Since regular languages are closed under reversal, automaticity
is independent of the direction in which the digits are read.
By Lagrange's theorem the partial quotients of a quadratic irrational
are eventually periodic, so the digit alphabet is finite and the
language of admissible words (including leading zeros) is regular.
For any irrational with bounded partial quotients,
a subset of the nonnegative integers is $\xi$-Ostrowski automatic if
its language of representations is regular. For the canonical
representation of zero we take the empty word. If $L$ is the
language of canonical representations of a set, then $0^*L$
is its language of padded representations. Conversely,
intersecting with the regular language of canonical words
recovers $L$. Thus padding does not change automaticity.

Suppose that we fix the first few digits $w$ of an
Ostrowski representation and allow the remaining $k$
digits to vary. We denote the integers with admissible
representations of this form by $I(w,k)$.

\begin{lemma}\label{lem:intervals}
For $k\geq1$, a nonempty $I(w,k)$ is an interval of
$q_k$ or $q_{k-1}$ consecutive integers, depending on
the last digit of $w$. Its smallest element is
represented by $w0^k$.
\end{lemma}

\begin{proof}
Recall that the admissible words of length $k$ represent
the integers $0,\ldots,q_k-1$ in lexicographic order.
Depending on the last digit of $w$, either all these
words are admissible suffixes or only those starting
with zero, which represent $0,\ldots,q_{k-1}-1$.
\end{proof}

Define the function $f:\T=\R/\Z\to\{-1,1\}$ by
\[
 f(x)=
 \begin{cases}
 1,&0\leq x<1/2,\\
 -1,&1/2\leq x<1.
 \end{cases}
\]
Then $S_n=\sum_{j=1}^n f(j\xi+\gamma/2)$.
The function has integral zero and total variation $4$ on the circle.
The Denjoy--Koksma inequality states that for a function
$g$ of bounded variation on the circle,
\begin{equation}\label{eq:DK}
 \left|\sum_{j=1}^{q_k}g(x+j\xi)-q_k\int_{\T}g\right|
 \leq\Var(g)
\end{equation}
for every $x\in\T$ and every convergent denominator $q_k$.
In our case, the integral $\int_{\T}f$ is equal to zero.
If we take $x=h\xi+\gamma/2$, then the Denjoy-Koksma inequality gives  
\begin{equation}\label{eq:blocks}
 |S_{h+q_k}-S_h|\leq4\qquad(h\geq0).
\end{equation}

For walks without an offset we know considerably more
about the values at the convergents. In earlier work
with Wan Fokkink and Jan van de Lune \cite{FFL}, we
used repetitions and reflections to derive recurrence
relations for the partial sums. In particular, for $k\geq1$,
\[
 S_{q_k}(\xi,0)=
 \begin{cases}
 0,&q_k\text{ even},\\
 (-1)^k,&q_k\text{ odd}.
 \end{cases}
\]

The repetition principle of \cite{FFL} relies on the
observation that translating by $q_k\xi$ on the circle
changes few of the signs. We extend this observation
from convergent denominators to integers whose
Ostrowski representation ends in zeros.

\begin{lemma}\label{lem:shift}
Let $k\geq2$. If the $\xi$-Ostrowski representation
of $h$ ends in at least $k$ zeros, then
\begin{equation}\label{eq:shift}
 |S_{h+t}-S_h-S_t|\leq2
 \qquad(0\leq t\leq q_k).
\end{equation}
\end{lemma}

\begin{proof}
Put $\varepsilon_i=q_i\xi-p_i$.
The recurrence relations for $p_i$ and $q_i$ give
\[
 \varepsilon_{i+1}
 =a_{i+1}\varepsilon_i+\varepsilon_{i-1}.
\]
Since
$h=\sum_{i\geq k}b_iq_i$, we have
\[
 h\xi\equiv E(h):=\sum_{i\geq k}b_i\varepsilon_i
 \pmod 1.
\]

Put $e_i=|\varepsilon_i|$.
The convergent errors alternate in sign, with
$\varepsilon_i=(-1)^ie_i$, and satisfy the identity
\[
 a_{i+1}e_i=e_{i-1}-e_{i+1}.
\]
Expanding $E(h)$ in terms of the absolute errors gives
\[
 (-1)^kE(h)=b_ke_k-b_{k+1}e_{k+1}
             +b_{k+2}e_{k+2}-\cdots.
\]
Using $b_i\leq a_{i+1}$, the sum of the positive
terms is bounded by the telescoping sum
\[
 \begin{aligned}
 a_{k+1}e_k+a_{k+3}e_{k+2}+\cdots
 &=(e_{k-1}-e_{k+1})+(e_{k+1}-e_{k+3})+\cdots\\
 &=e_{k-1}.
 \end{aligned}
\]
Similarly, the sum of the absolute values of the
negative terms is bounded by $e_k$. Since the
expansion of $h$ is finite, both bounds are strict.
Hence
\[
 -e_k<(-1)^kE(h)<e_{k-1}.
\]
In particular, $|E(h)|<e_{k-1}<1/q_k$.

Now consider the first $q_k$ steps of the walk.
Any two of the rotation points $j\xi+\gamma/2$,
$1\leq j\leq q_k$, differ by $d\xi$ modulo $1$,
where $0<|d|<q_k$. By the best approximation property
of convergents, their distance $\norm{d\xi}$ on the circle
is at least $e_{k-1}$, where $\norm{\cdot}$ denotes distance
to the nearest integer.

To compare $S_{h+t}-S_h$ with $S_t$, note that
\[
 S_{h+t}-S_h
 =\sum_{j=1}^t f(j\xi+\gamma/2+h\xi),
 \qquad
 S_t=\sum_{j=1}^t f(j\xi+\gamma/2).
\]
Since $h\xi\equiv E(h)\pmod 1$, we obtain
$S_{h+t}-S_h$ from $S_t$ by translating the
rotation points by $E(h)$.

A step changes sign only when its rotation point
crosses one of the two discontinuities of~$f$.
The points that can cross a discontinuity lie in
a half-open interval of length $|E(h)|<e_{k-1}$.
Since the distance between rotation points
is at least $e_{k-1}$, at most one point
can cross each discontinuity.
At one discontinuity the change is from $1$ to $-1$,
and at the other it is from $-1$ to $1$.
Thus the two changes, if both occur, cancel.
Consequently,
\[
 |S_{h+t}-S_h-S_t|\leq2
 \qquad(0\leq t\leq q_k).
\]
\end{proof}

\section{Automaticity of the sign sequence}\label{sec:sign}

The steps of the walk are given by
\[
 u(n)=S_{n+1}-S_n=(-1)^{\lfloor 2(n+1)\xi+\gamma\rfloor}.
\]
For quadratic $\xi$ and $\gamma\in\Q(\xi)$, we use
the approximation errors $\varepsilon_i=q_i\xi-p_i$
of the convergents to construct a finite automaton
that calculates $u(n)$.

Put $K=\Q(\xi)$ and denote algebraic conjugation in
$K$ by $z\mapsto z^*$. If $n=\sum_i b_iq_i$ is the
Ostrowski representation of $n$, put
\[
 E(n)=\sum_{i\geq0}b_i\varepsilon_i,\qquad
 \varepsilon_i=q_i\xi-p_i.
\]
Since $n\xi-E(n)=\sum_i b_ip_i\in\Z$ and $f$ is
periodic with period one, we have
\[
 u(n)=f(E(n)+\xi+\gamma/2).
\]
If
\[
 \frac{m}{2}-\xi-\frac{\gamma}{2}
 \leq E(n)<
 \frac{m+1}{2}-\xi-\frac{\gamma}{2},
\]
then $u(n)=(-1)^m$.
The errors $\varepsilon_i$ decrease exponentially in
absolute value and the digits $b_i$ are bounded, so
$E(n)$ is uniformly bounded. Hence we only need to
consider finitely many of these intervals, all of
whose endpoints belong to $K$ if $\gamma\in K$.

To construct an automaton for $u(n)$, it therefore
suffices to construct an automaton that decides whether
$E(n)<\theta$ for a given $\theta\in K$.
The difficulty is that $E(n)$ can take infinitely
many values. The following observation about quadratic
fields will allow us to get by with finitely many states.

\begin{lemma}\label{lem:lattice}
Let $K$ be a real quadratic field and let $\rho$ be
a unit in $\mathcal O_K$ with $0<\rho<1$.
Let $D$ be a finite subset of $\mathcal O_K$ and
let $R_0\in\mathcal O_K$.
Consider the recurrence
\[
 R_{j+1}=\rho^{-1}(R_j-c_j),
 \qquad c_j\in D.
\]
For any fixed $M>0$, there are only finitely many
possible values of $R_j$ satisfying $|R_j|\leq M$,
as $j$ and the sequence of elements $c_j$ vary.
\end{lemma}

\begin{proof}
Recall that $\mathcal O_K$ forms a lattice in $\R^2$
under the embedding
\[
 z\longmapsto(z,z^*).
\]
Since $\rho$ is a unit, all $R_j$ belong to
$\mathcal O_K$. It therefore suffices to show that
the conjugates $R_j^*$ are uniformly bounded.

Taking conjugates in the recurrence, we get
\[
 R_{j+1}^*=(\rho^*)^{-1}(R_j^*-c_j^*).
\]
Since $\rho$ is a quadratic unit, we have
$|\rho^*|=1/\rho$. Put
\[
 C=\max_{c\in D}|c^*|,
 \qquad
 M^*=\max\left\{|R_0^*|,\frac{\rho C}{1-\rho}\right\}.
\]
It follows by induction that $|R_j^*|\leq M^*$
for every $j$, since
\[
 |R_{j+1}^*|
 \leq \rho(|R_j^*|+C)
 \leq \rho(M^*+C)
 \leq M^*,
\]
where the last inequality is equivalent to
$M^*\geq \rho C/(1-\rho)$, which holds by our
choice of $M^*$.
The residuals for which $|R_j|\leq M$ therefore
correspond to lattice points in the rectangle
$[-M,M]\times[-M^*,M^*]$, of which there are only
finitely many.
\end{proof}

\begin{lemma}\label{lem:threshold}
For every $\theta\in K$, the set
\[
 \{n\geq0:E(n)<\theta\}
\]
is $\xi$-Ostrowski automatic. The corresponding
automaton can be constructed from $\xi$ and $\theta$.
\end{lemma}

\begin{proof}
Take an even period length $P$ of the continued fraction.
The convergent errors are multiplied by a fixed factor
each time we go through a period. More precisely, for
sufficiently large $r\geq1$ there is a quadratic unit
$\rho\in K$, $0<\rho<1$, such that
\begin{equation}\label{eq:geom}
 \varepsilon_{i+P}=\rho\varepsilon_i\qquad(i\geq r).
\end{equation}
Indeed, writing $\alpha_j=[a_j;a_{j+1},\ldots]$ for the
complete quotients, the continued fraction identity
\[
 \xi=\frac{p_i\alpha_{i+1}+p_{i-1}}
 {q_i\alpha_{i+1}+q_{i-1}}
\]
gives $\varepsilon_i/\varepsilon_{i-1}=-1/\alpha_{i+1}$.
Since the complete quotients are periodic from some
index on, the product of these ratios over one even
period is the same positive number $\rho<1$ at each
sufficiently large index.
The errors satisfy the recurrence
\[
 \varepsilon_{i+1}=a_{i+1}\varepsilon_i+\varepsilon_{i-1}.
\]
Thus the recurrence on the pairs
$(\varepsilon_i,\varepsilon_{i-1})$ over a period is
given by a product of $P$ integer matrices
$\left(\begin{smallmatrix}a_{i+1}&1\\1&0\end{smallmatrix}\right)$,
each of determinant $-1$. Since $P$ is even, the
product has determinant~$1$.
Its eigenvalue $\rho$ is an
algebraic unit in $K$.

Let $A=\{0,1,\ldots,\max_i a_i\}$ be the digit alphabet.
We read the Ostrowski representation from least to most
significant. The first $r$ digits contribute
\[
 c_{-1}=\sum_{i=0}^{r-1}b_i\varepsilon_i.
\]
We divide the remaining digits into successive blocks
of length $P$, padding with zeros if necessary.
Let $\mathcal B=A^P$ be the alphabet of these blocks
and define the contribution of a block by
\[
 c:\mathcal B\longrightarrow K,\qquad
 c(b_0,\ldots,b_{P-1})
 =\sum_{i=0}^{P-1}b_i\varepsilon_{r+i}.
\]
Write $B_j=(b_{r+jP},\ldots,b_{r+jP+P-1})$ and
$c_j=c(B_j)$. By \eqref{eq:geom},
\[
 E(n)=c_{-1}+\sum_{j\geq0}\rho^j c_j.
\]
If the input ends within the first $r$ digits, we
complete these digits with zeros and simply check
whether $c_{-1}<\theta$.
Otherwise, after reading the first $r$ digits, we
put $R_0=\theta-c_{-1}$. Reading the remaining
digits in blocks of length $P$, we need to decide
whether
\[
 \sum_{j\geq0}\rho^j c_j<R_0.
\]

We first work with the blocks as our alphabet.
The initial state is determined by $R_0$. After reading
$j$ blocks we have subtracted the contributions of these
blocks and rescaled the inequality. We need to decide
whether
\[
 \sum_{\ell\geq0}\rho^\ell c_{j+\ell}<R_j.
\]
Reading the next block $B_j$ gives us its contribution
$c_j$. Subtracting $c_j$ from both sides of the
inequality and dividing by $\rho$, we obtain
\[
 \sum_{\ell\geq0}\rho^\ell c_{j+1+\ell}
 <\rho^{-1}(R_j-c_j).
\]
Thus we update the residual according to the recurrence
\begin{equation}\label{eq:residual}
 R_{j+1}=\rho^{-1}(R_j-c_j).
\end{equation}

The automaton has three types of states: an absorbing
accepting state, an absorbing rejecting state, and
states labelled by residuals $R\in K$. Put
\[
 M=\frac{\max_{B\in\mathcal B}|c(B)|}{1-\rho}.
\]
Regardless of the remaining input, we have
\[
 \left|\sum_{\ell\geq0}\rho^\ell c_{j+\ell}\right|
 \leq\sum_{\ell\geq0}\rho^\ell |c_{j+\ell}|
 \leq M.
\]
So if $R_j>M$, the inequality holds, and if $R_j<-M$,
it fails. In either case it does not matter which
digits we read from now on.
We only need to keep track of residuals in $[-M,M]$.

There are finitely many possible initial residuals $R_0$
and finitely many block contributions $c(B)$.
Choose a positive integer $d$ such that all $dR_0$
and $dc(B)$ belong to $\mathcal O_K$.
The scaled residuals satisfy
\[
 dR_{j+1}=\rho^{-1}(dR_j-dc_j).
\]
We are now in the situation of Lemma~\ref{lem:lattice},
with bound $dM$. There are only finitely many
residuals $R_j$ with $|R_j|\leq M$.

Let $\mathcal R$ be the finite set of these residuals.
The state set of the automaton is
\[
 Q=\{q_{\rm acc},q_{\rm rej}\}\cup\mathcal R.
\]
Define
\[
 \pi(R)=
 \begin{cases}
 q_{\rm acc},& R>M,\\
 q_{\rm rej},& R<-M,\\
 R,& |R|\leq M.
 \end{cases}
\]
The initial state is $\pi(R_0)$ and the transition
from a residual state $R$ upon reading a block
$B\in\mathcal B$ is
\[
 \delta(R,B)=\pi\bigl(\rho^{-1}(R-c(B))\bigr).
\]
Both $q_{\rm acc}$ and $q_{\rm rej}$ have a loop
for every input block. When the input ends, the
remaining sum is zero. Hence the set of accepting
states is
\[
 F=\{q_{\rm acc}\}\cup\{R\in\mathcal R:R>0\}.
\]
Appending zero blocks does not change acceptance:
before saturation, the residual is multiplied by
$\rho^{-1}>0$, which preserves its sign.

Starting from the finitely many possible initial states,
we compute the transitions until no new states are found.
If $K=\Q(\sqrt{D})$ with $D$ a positive squarefree integer,
we can store a field element as a pair of rational numbers
$(a,b)$ representing $a+b\sqrt{D}$. Equality and the sign
of such an element can be decided by rational arithmetic
(comparing $a^2$ with $Db^2$ when the terms have opposite
signs). No rounding is required.

We still have to go from blocks back to digits.
We use additional states to store the first $r$ digits
and, thereafter, the digits of an unfinished block.
If the input ends before we have read the first $r$
digits, we complete them with zeros and accept precisely
when $c_{-1}<\theta$, where $c_{-1}$ is their contribution. A state with an unfinished
block is accepting if the block transition after filling
in zeros leads to an accepting state of the block automaton.
Thus we need no extra input at the end of the word.
Finally, we intersect with the regular language of
admissible Ostrowski representations.
\end{proof}

\begin{corollary}\label{cor:sign}
For $\gamma\in K$, the sign sequence $u(n)$ is
$\xi$-Ostrowski automatic. The corresponding DFAO
can be constructed from $\xi$ and $\gamma$.
\end{corollary}

\begin{proof}
As we noted before Lemma~\ref{lem:threshold}, the
sign $u(n)$ is determined by finitely many
comparisons of $E(n)$ with elements of $K$.
Taking the product of the automata for these
comparisons gives a DFAO for $u(n)$.
\end{proof}

Corollary~\ref{cor:sign} also follows from the result
of Schaeffer, Shallit and Zorcic \cite[Theorem 9]{SSZ}
on synchronization of Beatty sequences when the continued
fraction of $\xi$ is periodic after the integer part
(reducing $\gamma$ modulo $2$ if necessary).
Our argument uses only the parity of the Beatty sequence
and allows for a preperiod.

\section{Level sets of walks bounded on one side}
\label{sec:weighted}

We now show that the level sets of the walk are
automatic if the walk is bounded on one side.
Our first step is to construct a weighted automaton
from the automaton for the increments, such that
the sum of the integer weights along the path
representing $n$ equals the height $S_n$ of the walk.

We decompose the interval $[0,n)$ into blocks according
to the Ostrowski representation of $n$, reading the
digits from most to least significant.
For example, suppose that $n$ has admissible
representation $1011$. The integers smaller than $n$
have padded admissible representations of one of
the following forms:
\[
 0***,\qquad 100*,\qquad 1010,
\]
where the stars stand for arbitrary digits, subject
to the admissibility conditions.
The three blocks correspond to the three positions
at which a smaller representation can first differ
from the representation of $n$.
To calculate $S_n$, we sum the contributions of
these three blocks.

In general, let $d_1\cdots d_\ell$ be the Ostrowski
representation of $n$. Every integer smaller than $n$
has a unique padded representation of length $\ell$
which is lexicographically smaller than
$d_1\cdots d_\ell$. It therefore belongs to exactly
one of the blocks of the form
\[
 d_1\cdots d_{i-1}e*^{\ell-i},
 \qquad e<d_i,
\]
where $1\leq i\leq\ell$.
By Lemma~\ref{lem:intervals}, each nonempty block
represents an interval $[h,h+r)$ of consecutive integers,
where $r=q_{\ell-i}$ or $r=q_{\ell-i-1}$ if $i<\ell$,
and $r=q_0=1$ if $i=\ell$.
Its contribution to $S_n$ is
\[
 \sum_{j=h}^{h+r-1}u(j)=S_{h+r}-S_h.
\]
Since $r$ is a convergent denominator, the
Denjoy--Koksma estimate \eqref{eq:blocks} gives
\[
 |S_{h+r}-S_h|\leq4.
\]
We now show how to calculate these bounded
contributions using a finite automaton.

By Corollary~\ref{cor:sign}, the sequence $u(n)$ is
Ostrowski automatic for every $\gamma\in K$.
Reversing the two regular output languages, we obtain
a deterministic finite automaton with output (DFAO)
$(Q,A,\delta,s_0,\tau)$ that reads the digits from most
to least significant, outputs $u(n)$ on padded admissible
representations of $n$, and outputs $0$ on all inadmissible
words.
We assume that all states are reachable and extend
$\delta$ to words in the usual way.

To calculate the contribution of a block $w*^k$,
we need not feed all its words into the automaton
separately. Once the prefix $w$ has been read,
the contribution depends only on the state
$s=\delta(s_0,w)$ and the number $k$ of digits left
to read. We therefore define
\[
 T_k(s)=\sum_{v\in A^k}\tau(\delta(s,v)).
\]
Inadmissible words contribute zero.
For $k=0$ we have $T_0=\tau$.
By considering the first digit of a continuation of
length $k+1$, we obtain
\begin{equation}\label{eq:iterate}
 T_{k+1}=F(T_k),\qquad
 F(T)(s)=\sum_{d\in A}T(\delta(s,d)).
\end{equation}
Thus the vectors $T_k$ can be calculated successively
by iterating the map $F$.

\begin{lemma}\label{lem:finite}
The sequence of vectors $(T_k)_{k\geq0}$ is eventually
periodic.
\end{lemma}

\begin{proof}
Since every state $s$ is reachable, say by a word $w$,
the entry $T_k(s)$ is the contribution of the block
$w*^k$. If the block is empty, the contribution is zero.
Otherwise, by Lemma~\ref{lem:intervals} and \eqref{eq:blocks},
it is at most $4$ in absolute value. 
Thus the vectors $T_k$ belong to the finite set
$\{-4,\ldots,4\}^Q$.
Consequently, $T_i=T_j$ for some $i<j$.
Since $T_{k+1}=F(T_k)$, we then have $T_{i+p}=T_{j+p}$
for every $p\geq0$.
\end{proof}

In the next lemma we construct a weighted
automaton: each accepted word labels a unique accepting
path.
Each transition carries an integer weight, and the weight
of a path is the sum of its transition weights.

\begin{lemma}\label{lem:weighted}
Let $\xi$ be a quadratic irrational and
$\gamma\in\Q(\xi)$. There is an effectively constructible
finite automaton with integer weights on its transitions
such that every admissible $\xi$-Ostrowski word labels
exactly one accepting path, no inadmissible word labels
an accepting path, and the total weight of the accepting
path for a representation of $n$ is $S_n$.
\end{lemma}

\begin{proof}
By Lemma~\ref{lem:finite}, the set
\[
 \mathcal V=\{T_k:k\geq0\}
\]
is finite and can be determined by iterating
\eqref{eq:iterate} until a vector repeats.

We define a weighted finite automaton over the
digit alphabet $A$ as follows:
\begin{itemize}
 \item The state set is $Q\times\mathcal V$.
 \item The set of initial states is
 \[
  \{s_0\}\times\mathcal V.
 \]
 \item The set of accepting states is
 \[
  \{(s,T_0):s\in Q,\ \tau(s)\ne0\}.
 \]
 \item There is a transition
 \[
  (s,V)\xrightarrow{d}(t,W)
 \]
 if and only if $t=\delta(s,d)$ and $V=F(W)$,
 with weight
 \begin{equation}\label{eq:weight}
  c(s,d,W)=\sum_{e<d}W(\delta(s,e)).
 \end{equation}
\end{itemize}

By the definition of the transitions, the only
possible accepting path labelled $d_1\cdots d_\ell$
has successive states
\[
 (s_0,T_\ell),(s_1,T_{\ell-1}),\ldots,(s_\ell,T_0),
\]
where $s_i=\delta(s_{i-1},d_i)$.
Indeed, the first coordinates are determined
forwards from $s_0$ by $\delta$. If the second
coordinate at step $i$ is $V_i$, then $V_\ell=T_0$
and $V_{i-1}=F(V_i)$, so $V_i=T_{\ell-i}$ is
uniquely determined backwards.
This path is accepting if and only if
$\tau(s_\ell)\ne0$, that is, if and only if
$d_1\cdots d_\ell$ is admissible.

By \eqref{eq:weight}, its $i$-th transition has weight
\[
 c(s_{i-1},d_i,T_{\ell-i})
 =\sum_{e<d_i}T_{\ell-i}(\delta(s_{i-1},e)).
\]
The summands are the contributions of the blocks
\[
 d_1\cdots d_{i-1}e*^{\ell-i},
 \qquad e<d_i.
\]
As $i$ and $e$ vary, the nonempty blocks partition
$[0,n)$, as explained above. Thus the total weight of
the path is $\sum_{j=0}^{n-1}u(j)=S_n$.
\end{proof}

\begin{theorem}\label{thm:positive}
Let $\xi$ be a quadratic irrational and $\gamma\in\Q(\xi)$.
One can decide whether the walk $S_n(\xi,\gamma)$ is
bounded from below or from above. If it is bounded on
one side, every level set $Z_a(\xi,\gamma)$ is
$\xi$-Ostrowski automatic, and an automaton for
this set can be constructed from $\xi$, $\gamma$ and $a$.
\end{theorem}

\begin{proof}
We use the weighted automaton of Lemma~\ref{lem:weighted}
and remove all states that do not lie on an accepting path.
The total weights of the accepting paths in the remaining
graph are precisely the values of $S_n$.
Unboundedness of the walk is determined by the weights
of the directed cycles in this graph.

If the graph contains a negative directed cycle, we can
traverse it arbitrarily often along an accepting path,
so the walk is unbounded from below.
Conversely, in the absence of negative cycles, we can
reduce any path to a simple path by removing cycles
without increasing its weight.
Let $N$ be the number of states and $W$ the maximum
absolute transition weight.
Since a simple path has at most $N-1$ transitions,
every path has weight at least $-M$, where $M=(N-1)W$.
Thus the walk is unbounded from below if and only if
the graph contains a negative cycle.
Reversing the signs of the weights gives the analogous
criterion for unboundedness from above.
We can therefore decide one-sided boundedness by
checking for positive and negative cycles in a finite graph.

Suppose that the walk is bounded from below and fix
a level $a\in\Z$. If $a<-M$, its level set is empty.
Recall that the transitions of the weighted automaton
correspond to jumps between heights of the walk,
rather than to individual steps.
Since every path has weight at least $-M$, the
accumulated weight can decrease by at most $M$
along any subsequent path, regardless of its length.
Once the accumulated weight exceeds $a+M$, it can
therefore never return to level $a$.
More precisely, if a prefix of an accepting path of
total weight $a$ has weight $b$, then the remaining
path has weight $a-b$. Since both are at least $-M$,
we have
\begin{equation}\label{eq:range}
 -M\leq b\leq a+M.
\end{equation}

Thus we only need to keep track of the accumulated
weight in the finite set
\[
 B=[-M,a+M]\cap\Z.
\]
We construct a finite automaton whose states are pairs
$(s,b)$, where $s$ is a state of the weighted automaton
and $b\in B$.
A transition from $s$ to $t$ with label $d$ and weight
$c$ gives rise to a transition
\[
 (s,b)\xrightarrow{d}(t,b+c)
\]
whenever $b+c\in B$.
The initial states are the pairs $(s,0)$ with $s$ initial,
and the accepting states are the pairs $(s,a)$ with
$s$ accepting in the weighted automaton.

By \eqref{eq:range}, no accepting path of total weight
$a$ is lost. Hence the new automaton accepts precisely
the admissible representations of integers $n$ with
$S_n=a$.

If the walk is bounded from above, we apply the same
construction with all weights negated and target level $-a$.
\end{proof}

\begin{remark}
Even if the walk is unbounded on both sides, the weighted
automaton of Lemma~\ref{lem:weighted} can recognize a level
set by keeping track of the accumulated weight in an integer
counter. The counter is initialized at zero and updated
at each transition. A word is accepted if the automaton
reaches an accepting state and the counter equals the
prescribed level. Such an automaton is called a blind
one-counter automaton \cite{Greibach}, since it does not
inspect the counter while reading the input.
It is also unambiguous: by Lemma~\ref{lem:weighted},
every accepted word has precisely one accepting path,
although the automaton need not be deterministic.

The counter can be implemented by a stack, storing its
absolute value on the stack and its sign in the finite
control, without introducing any further choices.
Consequently, the language of canonical Ostrowski
representations of each level set is unambiguous
context-free. If $c_k$ denotes the number of words of
length $k$ in this language, then the length generating
function
\[
 F(z)=\sum_{k\geq0}c_kz^k
\]
is algebraic by the Chomsky--Sch\"utzenberger theorem
\cite{CS}, that is, it satisfies a polynomial equation
over $\Q(z)$.

Replacing transition weights $c$ by $t^c$ gives a Laurent
polynomial transition matrix $M(t)$. The matrices
$M(e^{i\theta})$ are reminiscent of the twisted transfer
operators used by Bruin et al.\ \cite{BFRT}.
\end{remark}

\begin{remark}\label{rem:sqrt2}
Consider the homogeneous walk with
$\xi=1/\sqrt2=[0;1,\overline{2}]$.
Its convergent denominators
$q_0=q_1=1,q_2=3,q_3=7,\ldots$ are all odd
and satisfy $q_{k+1}=2q_k+q_{k-1}$ for $k\geq1$.
By Corollary~\ref{cor:parity}, the zeros are not automatic.
Nevertheless, we can count them explicitly along
a natural subsequence.

We use the repetition and reflection principles
from earlier work with Wan Fokkink and Jan van de
Lune \cite{FFL}.
Since $q_k$ is odd, the reflection principle gives
\[
 S_{q_k-1-j}=S_j,\qquad 0\leq j<q_k,
\]
and $S_{q_k}=(-1)^k$ for $k\geq1$.
To keep track of the heights visited by the walk, put
\[
 B_k(t)=\sum_{0\leq n<q_k}t^{S_n}.
\]
By reflection, the first and last $q_k$ terms
of $B_{k+1}(t)$ contribute identical polynomials
$B_k(t)$. For the middle $q_{k-1}$ terms,
the repetition principle gives
\[
 S_{q_k+j}=(-1)^k+S_j,
 \qquad 0\leq j\leq(q_{k-1}-1)/2.
\]
By reflection, this identity extends to all
$0\leq j<q_{k-1}$. Consequently,
\[
 B_{k+1}(t)=2B_k(t)+t^{(-1)^k}B_{k-1}(t),
 \qquad k\geq1,
\]
with initial conditions $B_0=B_1=1$.

Eliminating the odd-indexed polynomials gives
\[
 \sum_{m\geq0}B_{2m}(t)z^m
 =\frac{1-(2+t)z}{1-(4+t+t^{-1})z+z^2}.
\]
Put $N_m=q_{2m}$ and let
$C_m=\#\{0\leq n<N_m:S_n=0\}$.
Taking constant terms in $t$, we obtain
\[
 \sum_{m\geq0}C_mz^m
 =\frac12+\frac{1+z}{2\sqrt{1-6z+z^2}}.
\]
The dominant singularity is $3-2\sqrt2$.
Since
\[
 N_m=\frac{(1+\sqrt2)^{2m}+(1-\sqrt2)^{2m}}{2},
\]
singularity analysis \cite{FO} gives
\[
 C_m\sim\frac{N_m}{\sqrt{2\pi\nu\log N_m}},
 \qquad
 \nu=\frac{1}{4\sqrt2\log(1+\sqrt2)}.
\]

The recurrence also describes the distribution
of the heights. Substituting $t=e^s$, the dominant
root $\mu(s)$ of the recurrence for the
even-indexed polynomials satisfies
\[
 \mu^2-(4+2\cosh s)\mu+1=0.
\]
A Taylor expansion gives
\[
 \log\mu(s)
 =2\log(1+\sqrt2)+\frac{s^2}{4\sqrt2}+O(s^4).
\]
Since $B_{2m}(e^s)/B_{2m}(1)$ is the moment
generating function of $S_n$ when $n$ is chosen
uniformly from $\{0,\ldots,N_m-1\}$, it follows that
\[
 \frac{S_n}{\sqrt{\nu\log N_m}}
 \xrightarrow{\mathrm{d}}\mathcal N(0,1).
\]
Thus we recover an instance of Beck's temporal central
limit theorem \cite{Beck} along the subsequence $N_m$.
Since Avila et al.\ normalize the discrepancy as $S_n/2$,
comparison with their proof in
\cite[Theorem~5.1 and (5.2)]{ADDS} gives zero drift and
identifies $\sigma^2/\lvert\log\lambda\rvert=\nu$,
where $\lambda$ and $\sigma^2$ are the constants of
that paper.
Hence, by \cite[Theorem~4.4]{ADDS}, $C_m$ is
asymptotically $\sqrt2$ times the expected number of
returns to zero up to $N_m$ for a uniformly
distributed starting point.
\end{remark}

\section{Level sets of walks unbounded on both sides}
\label{sec:negative}

We now show that none of the level sets is automatic
if the walk is unbounded on both sides.
For this direction we only require that $\xi$ has
bounded partial quotients and impose no restriction
on the offset $\gamma$.
To prove nonautomaticity we use the Myhill--Nerode
theorem, one of the many methods discussed by Allouche,
Shallit and Yassawi \cite[Remark 7]{ASY}.

The idea is to select prefixes whose completions with
zeros give rise to different heights of the walk.
By Lemma~\ref{lem:shift}, the walk from each of these
heights closely resembles the walk from zero.
If the walk is unbounded on both sides, we can find
continuations that bring one of these heights to a
given level but not the others.
In this way we obtain arbitrarily many distinguishable
prefixes, which cannot be accommodated by a finite
automaton.

\begin{theorem}\label{thm:negative}
Let $\xi$ be irrational with bounded partial quotients
and let $\gamma\in\R$. If $S_n(\xi,\gamma)$ is unbounded
both from above and from below, then none of its level sets
$Z_a(\xi,\gamma)$ is $\xi$-Ostrowski automatic.
\end{theorem}

\begin{proof}
Suppose that $\sup_n S_n=+\infty$ and $\inf_n S_n=-\infty$.
Fix a level $a\in\Z$ and an integer $m\geq1$.
Choose a positive integer $H>a$ and then choose $L>0$
such that
\[
 S_L\leq a-\bigl(H+8(m-1)+5\bigr).
\]
Take $k\geq2$ sufficiently large that $q_{k-1}>L$.

Let $H_k$ be the set of nonnegative integers whose padded
Ostrowski representation ends in $k$ zeros. By
Lemma~\ref{lem:intervals}, these are the left endpoints
of a partition of the nonnegative integers into consecutive
intervals of lengths $q_k$ or $q_{k-1}$.
Indeed, the representations padded to length $\ell\geq k$
partition $[0,q_\ell)$ in this way, and these partitions
are compatible as $\ell$ increases.
By \eqref{eq:blocks}, the heights $S_h$ at successive
endpoints differ by at most $4$.
Moreover, the endpoint heights are unbounded from above.
Otherwise, the entire walk would be bounded from above,
since every integer is less than $q_k$ from the left
endpoint of its interval and the walk has unit steps.

For $1\leq i\leq m$, let $h_i$ be the first endpoint
at which the height is at least $H+8(i-1)$. Then
\[
 H+8(i-1)\leq S_{h_i}\leq H+8(i-1)+3.
\]
In particular, these heights differ pairwise by at least $5$.

By Lemma~\ref{lem:shift} and our choice of $L$,
\[
 S_{h_i+L}\leq S_{h_i}+S_L+2\leq a.
\]
Since $S_{h_i}>a$ and the walk has unit steps,
there is some $1\leq t_i\leq L$ such that
$S_{h_i+t_i}=a$.

Applying Lemma~\ref{lem:shift} twice, we obtain
\[
 \left|
 (S_{h_j+t_i}-S_{h_i+t_i})-(S_{h_j}-S_{h_i})
 \right|\leq4.
\]
Since the endpoint heights differ pairwise by at least $5$,
we conclude that
\begin{equation}\label{eq:distinguish}
 h_j+t_i\in Z_a(\xi,\gamma)
 \quad\Longleftrightarrow\quad i=j.
\end{equation}

Since $S_{h_j}\geq H>0$, every $h_j$ is positive.
Removing the last $k$ zeros from its canonical representation
leaves a nonempty prefix $w_j$. Let $v_i$ be the
representation of $t_i$ padded to length $k$.
Since $t_i\leq L<q_{k-1}$, the first digit of $v_i$
is zero. Thus $w_jv_i$ is admissible for every $i,j$,
even when the last digit of $w_j$ forces the next
digit to be zero. It is the canonical representation
of $h_j+t_i$.

By \eqref{eq:distinguish}, the continuation $v_i$ is
accepted after $w_i$ but not after $w_j$ if $j\ne i$.
Hence the prefixes $w_1,\ldots,w_m$ are pairwise
distinguishable in the Myhill--Nerode equivalence.
Since $m$ is arbitrary, the language of representations
of $Z_a(\xi,\gamma)$ is not regular.
\end{proof}

\begin{proof}[Proof of Theorem~\ref{thm:main}]
If the walk is bounded on one side, apply
Theorem~\ref{thm:positive}. Otherwise, apply
Theorem~\ref{thm:negative}. The decision procedure is that
of Theorem~\ref{thm:positive}.
\end{proof}

\section{The structure of the offsets}
\label{sec:arithmetic}

For quadratic $\xi$ and offsets $\gamma\in\Q(\xi)$,
Theorem~\ref{thm:main} reduces automaticity to one-sided
boundedness of the walk.
We now investigate the structure of the set of offsets
with this property, allowing arbitrary irrational
$\xi$ and real $\gamma$. Put
\[
 B_\xi=\{\gamma\in\R:S_n(\xi,\gamma)
          \text{ is bounded on one side}\}.
\]
The following observation describes a symmetry of this set.

\begin{proposition}\label{prop:orbit}
Let $\xi$ be irrational, let $\gamma\in\R$, and let
$m,\ell\in\Z$. Passing from $\gamma$ to
$\gamma'=\gamma+2m\xi+\ell$ preserves boundedness from
above and from below if $\ell$ is even, and interchanges
the two if $\ell$ is odd.
\end{proposition}

\begin{proof}
We have
\[
 S_n(\xi,\gamma')=(-1)^\ell
 \sum_{i=m+1}^{m+n}(-1)^{\lfloor 2i\xi+\gamma\rfloor}.
\]
The sum on the right differs from $S_n(\xi,\gamma)$ by
at most $2|m|$, uniformly in $n$.
\end{proof}

Thus $B_\xi$ is a union of cosets of the additive subgroup
$\Z+2\xi\Z$ of $\R$. We know from the work of Ying and
Zheng whether the coset containing zero is contained
in $B_\xi$.

\begin{proof}[Proof of Corollary~\ref{cor:parity}]
In the homogeneous case define the local discrepancy
\[
 D_n(\xi,1/2)
 =\sum_{j=1}^n\mathbf{1}_{[0,1/2)}(\{j\xi\})-\frac n2.
\]
We have $S_n(\xi,0)=2D_n(\xi,1/2)$.
One-sided boundedness of local discrepancy was studied by
Dupain and S\'os \cite{DS}.
We apply Theorem~1.2 of Ying and Zheng \cite{YZ} with
$c=1/2$, using the same indexing of the convergents
($q_{-1}=0$, $q_0=1$).
The discrepancy is bounded from below if and only if
$2\mid q_{m+2j}$ for some odd $m\geq-1$ and all $j\geq0$.
For boundedness from above, $m$ must be even.
By Proposition~\ref{prop:orbit}, one-sided boundedness
is the same for every offset in $\Z+2\xi\Z$ as for zero.
The corollary now follows from Theorem~\ref{thm:main}.
\end{proof}

For quadratic $\xi$, the parity criterion can be checked
directly from the recurrence
\[
 (q_i,q_{i-1})\longmapsto
 (a_{i+1}q_i+q_{i-1},q_i)
 \pmod 2.
\]
Since the partial quotients are eventually periodic,
so are the parities of the convergent denominators.
Keeping track of the position within the period and
the parity of the index makes the test effective.

To determine the other cosets in $B_\xi$, it suffices
to study nonnegative walks.

\begin{proposition}\label{prop:nonnegative}
Let $\xi$ be irrational and $\gamma\in\R$.
The walk $S_n(\xi,\gamma)$ is bounded from below if and
only if there are infinitely many integers $m\geq0$ such
that $S_n(\xi,\gamma+2m\xi)\geq0$ for all $n\geq0$ and
$S_n(\xi,\gamma+2m\xi)=0$ for infinitely many $n$.
\end{proposition}

\begin{proof}
We have
\[
 S_n(\xi,\gamma+2m\xi)
 =S_{m+n}(\xi,\gamma)-S_m(\xi,\gamma).
\]
If the walk is bounded from below, the Denjoy--Koksma
bound $|S_{q_k}(\xi,\gamma)|\leq4$ ensures that
$L=\liminf_{n\to\infty}S_n(\xi,\gamma)$ is a finite integer.
The walk eventually stays at or above $L$ and visits $L$
infinitely often. Every sufficiently late visit $m$ to $L$
therefore gives a nonnegative walk with infinitely many zeros.
Conversely, even one such restart suffices for boundedness
from below, by the same identity.
\end{proof}

If we put
\[
 P_\xi=\{\gamma\in\R:S_n(\xi,\gamma)\geq0
                       \text{ for all }n\geq0\},
\]
then Propositions~\ref{prop:orbit}
and~\ref{prop:nonnegative} give
\[
 B_\xi=P_\xi+\Z+2\xi\Z.
\]
Hence the arithmetic problem is to determine which
cosets of $\Z+2\xi\Z$ contain an offset giving a
nonnegative walk with infinitely many zeros.

By decreasing continuous approximation and compactness,
Peres's lemma \cite{Peres} applies to the upper semicontinuous
observable that takes the value $1$ on $[0,1/2]$ and $-1$
elsewhere on the circle. Changing its value at $1/2$ affects
at most one step of the walk, so there is a starting point
for which our walk is bounded from below.
Thus $P_\xi$ is nonempty by Proposition~\ref{prop:nonnegative},
and $B_\xi$ is dense modulo $2$.
Nevertheless, $B_\xi$ has Lebesgue measure zero.
The latter is a special case of a result of Hal\'asz
\cite{Halasz}, for which we give a short proof here.

By Kesten's theorem \cite{Kesten}, no walk can be
bounded on both sides, since the length $1/2$ of the
semicircle does not belong to $\Z+\xi\Z$.
The offsets giving walks bounded from below and those
giving walks bounded from above therefore constitute
two disjoint measurable sets.
Both are invariant under the irrational rotation
$\gamma\mapsto\gamma+2\xi$ modulo $2$, and they are
translates of one another by $1$.
By ergodicity, both must have measure zero.

This measure-theoretic observation does not determine
which offsets in the quadratic field belong to $B_\xi$.
In the next section we use Ralston's construction to
find elements of $P_\xi$ in $\Q(\xi)$ for quadratic $\xi$.

\section{Heavy points in the quadratic field}
\label{sec:heavy}

The preceding section reduces the arithmetic problem
to understanding the set $P_\xi$ of offsets giving
nonnegative walks. Peres's theorem guarantees that
this set is nonempty, but does not tell us whether
it contains an element of $\Q(\xi)$.
For this we turn to Ralston's continued-fraction
construction of heavy points \cite{RalHeavy}.

Ralston uses the function
\[
 f_+(x)=\mathbf{1}_{[0,1/2]}(\{x\})-
        \mathbf{1}_{(1/2,1)}(\{x\}),
 \qquad
 R_n(x)=\sum_{j=0}^{n-1}f_+(x+j\xi).
\]
His convention differs from ours at $1/2$, where he
takes a step to the right rather than to the left.
A point $x$ is called heavy if $R_n(x)\geq0$ for all
$n\geq1$, and strictly heavy if $R_n(x)>0$ for all
$n\geq1$. 
If a walk is bounded from below, we can restart it at
its minimum to obtain a heavy point. If the minimum
is attained only finitely often, restarting at the last
visit to the minimum gives a strictly heavy point.
Ralston showed that for every irrational $\xi$ there
is a unique strictly heavy point $x_\xi\in[0,1)$.

We write $H_\xi\subset[0,1)$ for Ralston's
set of heavy starting points, to distinguish it from the
set $P_\xi$ of offsets in the preceding section.
Numbered references to \cite{RalHeavy} below follow the
arXiv version.

Let $G(\theta)=1/\theta\pmod 1$ denote the Gauss map and
let $a_i(\theta)$ be the partial quotients of
$\theta\in(0,1)$. Ralston's renormalization is
\[
 g(\theta)=
 \begin{cases}
 1-\theta,&a_1(\theta)=1,\\
 1/(1+G(\theta)),&a_1(\theta)>1\text{ odd},\\
 G^2(\theta),&a_1(\theta)\text{ even}.
 \end{cases}
\]
In terms of continued fractions, $g$ removes an initial
$1$ and increases the next partial quotient by one,
replaces an odd first partial quotient greater than one
by $1$, or removes the first two partial quotients if
the first is even. Thus if the first partial quotient is
odd and all subsequent partial quotients are even, the first
partial quotient remains odd under every application of $g$.

For a quadratic irrational $\xi$ the orbit under $g$ is
eventually periodic, by \cite[Proposition 4.4]{RalSub}.
Put $\delta=\delta(\theta)=1-2\lfloor a_1(\theta)/2\rfloor\theta$
and define the affine map
\[
 T_\theta(x)=
 \begin{cases}
 1/2-x,&a_1(\theta)=1,\\
 \delta x,&a_1(\theta)>1.
 \end{cases}
\]
This map $T_\theta$ transports heavy points for $g(\theta)$ back
to heavy points for $\theta$.
By Ralston \cite[Lemma~3.1.1 and Corollary~3.1.3]{RalHeavy},
$T_\theta$ maps $H_{g(\theta)}$ into $H_\theta$ and
$x_\theta=T_\theta(x_{g(\theta)})$. If $a_1(\theta)$ is even,
there is also a second map $x\mapsto\delta x+\delta$ taking
$H_{g(\theta)}$ into $H_\theta$.

The absolute value of the slope of $T_\theta$ is
$\delta$, which equals $1$ if $a_1(\theta)=1$
and is less than $1/2$ otherwise.
Two consecutive reflections cannot occur.
Let $\eta$ be the first rotation number on the
eventual cycle of $\xi$ under $g$.
Iterating the identity $x_\theta=T_\theta(x_{g(\theta)})$
shows that the unique strictly heavy point $x_\eta$
is a fixed point of the composition of the affine
maps along the cycle. This composition is a contraction
with coefficients in $\Q(\xi)$, so its unique fixed
point $x_\eta$ belongs to $\Q(\xi)$.
Composing the affine maps along the preperiod
gives $x_\xi\in\Q(\xi)$.

When $a_1(\theta)$ is even, the availability of two
affine maps allows us to construct other heavy points
in the quadratic field.

\begin{lemma}\label{lem:heavyorbits}
Let $\xi$ be a quadratic irrational. If the eventual cycle
of its orbit under $g$ contains a rotation number whose
first partial quotient is even, then there are infinitely
many heavy points in $\Q(\xi)$ in distinct rotation orbits
(modulo $\Z+\xi\Z$). Otherwise, every heavy point belongs
to the single coset $x_\xi+\Z+\xi\Z$.
\end{lemma}

\begin{proof}
For a rotation number $\theta$, write
$\mathcal L_\theta=\Z+\theta\Z$.
We have
\[
 \delta\mathcal L_{g(\theta)}=\mathcal L_\theta.
\]
Indeed, if $a_1(\theta)=1$ then $\delta=1$ and
$g(\theta)=1-\theta$. Otherwise,
$\delta=1-2\lfloor a_1(\theta)/2\rfloor\theta$.
For odd $a_1(\theta)>1$ we have $\delta g(\theta)=\theta$,
and for even $a_1(\theta)$ we have
$\delta g(\theta)=\theta-a_2(\theta)\delta$.
In each case the two generators span the same additive
subgroup over $\Z$.

Suppose first that the cycle contains an even step.
Choose $\theta$ on the eventual cycle of $\xi$ under $g$.
Compose the affine maps along one period, doubling the
period if necessary to make the number of reflections even.
At an even step we have two choices, so we obtain
two distinct affine maps of $H_\theta$ into itself,
\[
 F_0(x)=dx+u,\qquad F_1(x)=dx+v,
 \qquad u\ne v,
\]
with $u,v\in\Q(\xi)$ and $0<d<1$, where $d$ is the product
of the contraction factors along the period.
The two translations are distinct since all the other
affine maps can be chosen to be the same and are injective.

Composing the lattice identities along the period gives
$d\mathcal L_\theta=\mathcal L_\theta$. Thus multiplication
by $d$ is a lattice automorphism. Under the two real
embeddings its determinant is $dd'=\pm1$, where $d'$
denotes the algebraic conjugate of $d$. Hence
$|d'|=1/d>1$.

Let $c=u/(1-d)$ be the fixed point of $F_0$.
For each $m\geq1$ the fixed point of $F_0^{m-1}\circ F_1$ is
\[
 y_m=c+\frac{d^{m-1}(v-u)}{1-d^m}.
\]
The heavy set is nonempty and closed (the function $f_+$
is upper semicontinuous), so these fixed points belong
to $H_\theta\cap\Q(\xi)$.
They are distinct and $y_m\to c$, while
\[
 y_m'\longrightarrow c'-\frac{v'-u'}{d'}.
\]
Composing the affine maps along the preperiod gives an
injective affine map over $\Q(\xi)$ taking
$H_\theta$ into $H_\xi$.
The images $x_m$ of the points $y_m$ are therefore heavy
points for $\xi$ in the quadratic field, and the pairs
$(x_m,x_m')$ form a convergent sequence of distinct points.

Now $\Z+\xi\Z$ is embedded as a lattice in $\R^2$ by
$x\mapsto(x,x')$. If the points $x_m$ belonged to only
finitely many rotation orbits, their images would lie in
finitely many translates of this lattice. Such a set
cannot contain a convergent sequence of distinct points.

Now suppose there are no even first partial quotients
in the eventual cycle.
The converse is closely related to Ralston's structure
theorem \cite[Lemma~5.0.6 and Proposition~5.1]{RalHeavy}.
We give a direct argument based on his renormalization
rules and our lattice identity.

When the first partial quotient is one, the entire heavy set
is the reflected heavy set $T_\theta(H_{g(\theta)})$.
For an odd first partial quotient greater than one,
Corollary~3.1.3 of \cite{RalHeavy} gives
$T_\theta(H_{g(\theta)})$ and an additional part lying
in $[\delta,1/2]$. Here $\delta>\theta$.
For an even first partial quotient, it gives translates
of $T_\theta(H_{g(\theta)})$ by integer multiples of
$\delta$, and possibly an additional part in
$[(a_2(\theta)+1)\delta,1/2]$. Since
$\theta/\delta=a_2(\theta)+G^2(\theta)$, this part also
lies to the right of $\theta$.

By Ralston \cite[(5)]{RalHeavy}, for $\theta<1/2$,
\[
 H_\theta\cap[\theta,1/2]=\{x_\theta+\theta\}.
\]
Thus the additional parts above can only introduce the
point $x_\theta+\theta$.

Put $C_\theta=x_\theta+\mathcal L_\theta$.
By the lattice identity and the identity for the strictly
heavy point, $T_\theta(C_{g(\theta)})=C_\theta$.
All the additional translations at even steps belong to
$\mathcal L_\theta$, and the isolated points belong to
$C_\theta$. Hence $H_{g(\theta)}\subset C_{g(\theta)}$
implies $H_\theta\subset C_\theta$.

Let $\theta$ lie on the entirely odd cycle and put
$\theta_i=g^i(\theta)$. Along the cycle we have
\[
 H_{\theta_i}\subset
 T_{\theta_i}(H_{\theta_{i+1}})\cup C_{\theta_i}.
\]
Since $T_{\theta_i}(C_{\theta_{i+1}})=C_{\theta_i}$,
any $y\in H_\theta\setminus C_\theta$ can be written,
for every $n\geq1$, as
\[
 y=T_{\theta_0}\circ\cdots\circ T_{\theta_{n-1}}(z_n)
\]
for some $z_n\in H_{\theta_n}\setminus C_{\theta_n}$.
The same composition maps $x_{\theta_n}$ to $x_\theta$.
Since $z_n,x_{\theta_n}\in[0,1/2]$, we have
\[
 |y-x_\theta|\leq
 \frac12\prod_{i=0}^{n-1}\delta(\theta_i)\longrightarrow0,
\]
as two consecutive reflections cannot occur.
Hence $y=x_\theta\in C_\theta$, a contradiction.
This proves $H_\theta\subset C_\theta$ on the cycle,
and backwards induction through the preperiod gives
$H_\xi\subset C_\xi$, completing the proof.
\end{proof}

\begin{proof}[Proof of Theorem~\ref{thm:offsetdichotomy}]
Denote the set of offsets giving one-sided boundedness
by $B_\xi$, as in Section~\ref{sec:arithmetic}.
We first observe that, for Ralston's heavy set,
\[
 B_\xi=2H_\xi+\Z+2\xi\Z.
\]
Indeed, if $x\in H_\xi$ then the walk with
offset $2(x-\xi)$ is bounded from below. Its partial
sums differ from $R_n(x)$ by at most $2$, since the
orbit of $x$ meets $1/2$ at most once.
Conversely, if a walk is bounded on one side, then
by Propositions~\ref{prop:orbit} and~\ref{prop:nonnegative}
we may add an element of $\Z+2\xi\Z$ to the offset
and obtain a nonnegative walk. The corresponding
starting point is heavy in Ralston's convention,
since changing the value at $1/2$ can only increase
the partial sums. This proves the identity.

If the eventual cycle contains no even step, then
Lemma~\ref{lem:heavyorbits} gives $B_\xi=2x_\xi+\Z+2\xi\Z$.
We can identify this coset without calculating $x_\xi$.
For a rotation number $\theta$, put
\[
 D_\theta=2x_\theta-\theta,\qquad
 M_\theta=\Z+2\theta\Z.
\]
The affine relations for the strictly heavy point and
the identities for $\delta g(\theta)$ in the proof of
Lemma~\ref{lem:heavyorbits} give
\[
 D_\theta=
 \begin{cases}
 -D_{g(\theta)},&a_1(\theta)=1,\\
 \delta D_{g(\theta)},&a_1(\theta)>1\text{ odd},\\
 \delta(D_{g(\theta)}-a_2(\theta)),&a_1(\theta)\text{ even}.
 \end{cases}
\]
On an entirely odd cycle, these relations are homogeneous.
Going once around the cycle multiplies $D_\theta$ by a
factor of absolute value strictly less than $1$, since
at least one step of the cycle has $a_1(\theta)>1$ and
$\delta<1$ there. Hence $D_\theta=0$ on the cycle.

We now work backwards through the preperiod. Since
$M_\theta=\Z+2\mathcal L_\theta$ and
$\delta-1\in2\mathcal L_\theta$, the lattice identity
in Lemma~\ref{lem:heavyorbits} gives
\[
 \delta M_{g(\theta)}
 =\delta\Z+2\mathcal L_\theta=M_\theta.
\]
It follows in all three cases that
$D_{g(\theta)}\in M_{g(\theta)}$ implies
$D_\theta\in M_\theta$. Thus
$2x_\xi-\xi\in\Z+2\xi\Z$ and
\[
 B_\xi=\xi+\Z+2\xi\Z.
\]
Since $\xi$ is irrational, this coset contains no rational
numbers.

In the other case Lemma~\ref{lem:heavyorbits} gives
heavy points in the quadratic field in infinitely many
distinct cosets modulo $\Z+\xi\Z$. Doubling these points
gives offsets in infinitely many distinct cosets modulo
$2\Z+2\xi\Z$, and passing to cosets modulo $\Z+2\xi\Z$
identifies at most two at a time. By the identity for
$B_\xi$, all these offsets give one-sided boundedness.
Propositions~\ref{prop:orbit} and~\ref{prop:nonnegative}
allow us to choose an offset in each coset giving a
nonnegative walk with infinitely many zeros, still in
$\Q(\xi)$. Its zero set is automatic by
Theorem~\ref{thm:main}.
\end{proof}

Case~(2) of Theorem~\ref{thm:offsetdichotomy} applies in
particular to every quadratic BR-number, since for these
numbers each application of $g$ removes two partial quotients. It also applies to the golden
ratio: for $\xi=(\sqrt5-1)/2=[0;\overline{1}]$ the map $g$
interchanges $\xi$ and $1-\xi=[0;2,1,1,\ldots]$.
For the golden ratio, Corollary~\ref{cor:parity} and
case~(2) of Theorem~\ref{thm:offsetdichotomy}, together
with Proposition~\ref{prop:orbit}, show that the offsets
in $\Q(\xi)$ giving automatic and nonautomatic level sets
each contain a coset of $\Z+2\xi\Z$ and are therefore dense.
Restarting a walk changes its offset by a multiple of
$2\xi$, and distinct starting points modulo $1$ have
distinct itineraries under the irrational rotation.
Thus the walks in distinct cosets cannot be obtained
by restarting one another.

For example, if $\xi=\sqrt2-1=[0;\overline{2}]$, then
$g(\xi)=\xi$ and $\delta=1-2\xi=\xi^2$.
The two affine maps can be taken to be
$x\mapsto\delta x$ and $x\mapsto\delta x+\delta$.
In this case the points in Lemma~\ref{lem:heavyorbits}
are given explicitly by
\[
 x_m=\frac{\delta^m}{1-\delta^m}.
\]
Ralston's full construction has three maps in this
case, with translations $0,\delta,2\delta$, and gives
a Cantor set of dimension $\log 3/\log(3+2\sqrt2)$
\cite[Example~7.0.1]{RalHeavy}.
For our two-map construction, the $x_m$ are in fact
pairwise distinct modulo $\Z+\xi\Z$.
Since $\delta'=1/\delta$, we have $x_m+x_m'=-1$.
An element of $\Z[\xi]=\Z[\sqrt2]$ of trace zero is an
integer multiple of $\sqrt2$. But the distinct points
$x_m$ all lie between $0$ and $1/2$, so no difference
$x_m-x_\ell$ for $m\ne\ell$ belongs to this lattice.
Moreover, $x_m$ cannot lie in the orbit of the strictly
heavy point $0$, since elements of $\Z[\sqrt2]$ have even
trace. If $x_m$ were in the orbit of $1/2$, then
$x_m+1/2$ would be an element of $\Z[\sqrt2]$ of trace zero,
which is impossible since it lies strictly between
$1/2$ and $1$.
If a heavy walk had a last return to zero at time $n$,
then its starting point translated by $n\xi$ modulo $1$
would be strictly heavy.
Since the $x_m$ avoid the orbit of the unique strictly
heavy point, their walks return to zero infinitely often.
They also avoid the orbit of $1/2$, so both conventions
for the observable agree on these walks. Thus every
$\gamma_m=2(x_m-\xi)$ gives a nonnegative walk with
infinitely many zeros, which form an automatic set by
Theorem~\ref{thm:main}, and these walks are not restarts
of one another.

For example, consider $\xi=1/\sqrt2=[0;1,2,2,\ldots]$.
Here the renormalization cycle alternates between
$[0;1,2,2,\ldots]$ and $[0;3,2,2,\ldots]$. Ralston
\cite[Example~7.0.2]{RalHeavy} already found $x_\xi=\xi/2$
in this example. The argument above explains why this
identity holds on every entirely odd renormalization cycle.
In particular, it is impossible to make the zeros automatic
by introducing a rational offset in case~(1) of
Theorem~\ref{thm:offsetdichotomy}.

\section{Records, linear recurrence and periodic signs}\label{sec:records}

We now return to the records.
Arias de Reyna and van de Lune \cite{AvdL} conclude
their paper with several open problems concerning
the records. They observed that the signs of the
record heights appear to be purely periodic and that the
record times appear to satisfy a system of recurrence
relations. They illustrate the latter observation
by a system of four recurrence relations for the
rotation number $\sqrt{3}$.

We interpret their second problem as asking whether,
for every quadratic irrational rotation number,
the sequence of record times eventually satisfies
a linear recurrence with constant coefficients.
Our conjecture on automaticity implies an affirmative
answer to this question, as well as eventual periodicity
of the signs of the record heights. Both conclusions follow
from a general result on sparse automatic sets, obtained by
adapting the arguments of Shallit \cite{Shallit94} to
quadratic Ostrowski numeration.

\begin{proposition}\label{prop:sparse}
Let $\xi$ be a quadratic irrational and let $A$ be
an infinite $\xi$-Ostrowski automatic set such that
\[
 \#(A\cap[0,N])=O(\log N).
\]
Then the increasing enumeration of $A$ eventually
satisfies a linear recurrence with integer coefficients.
Moreover, if $A$ is partitioned into finitely many
$\xi$-Ostrowski automatic subsets, the sequence of
their labels along the increasing enumeration is
eventually periodic.
\end{proposition}

\begin{proof}
Let $L$ be the regular language of canonical Ostrowski
representations of the elements of $A$.
By Lemma~\ref{lem:intervals}, the integers in $[0,q_k)$
are precisely those whose canonical representations
have length at most $k$.
By hypothesis, $L$ therefore contains $O(\log q_k)$
words of length at most $k$.
Since $q_k$ grows at most exponentially, this is $O(k)$.

For a regular language, this linear bound on the cumulative
number of words implies that the number of words of length
$k$ is bounded independently of $k$.
Let $D$ be the number of states of a DFA for $L$.
Suppose, to the contrary, that the number of words of
length $k$ is unbounded as $k$ varies.
Since there are only finitely many prefixes of length $D$,
we can find arbitrarily many, say $B$, words of the same
length $k\geq D$ sharing a common prefix of length $D$.
Reading this prefix gives a path of $D$ transitions.
Since the automaton has only $D$ states, some state occurs
twice along this path, giving a loop of length $d$,
with $1\leq d\leq D$.
Pumping this common loop gives at least $B$ distinct words
of each length $k+jd$, $j\geq0$.
Consequently, for $N\geq k$, the number of words in $L$
of length at most $N$ is at least
\[
 B\left(1+\left\lfloor\frac{N-k}{d}\right\rfloor\right).
\]
Since $B$ can be arbitrarily large and $d\leq D$,
this contradicts the linear bound on the number of
words of length at most $N$.

Thus $L$ is a slender regular language, in the sense
that the number of words of each length is bounded
independently of the length.
Each regular sublanguage corresponding to a part of the
partition is also slender. By Shallit \cite[Lemma 3]{Shallit94},
it is a finite union of languages of the form $uv^*w$.
(For the first assertion we take the trivial partition.)
Thus each such family carries a fixed label of the
partition. Ignoring finitely many words, we may assume
that $v$ is nonempty in each of these languages.
Choose a common multiple $P$ of the lengths of these
words $v$ and of twice the period of the continued
fraction of $\xi$.
By splitting the exponent of $v$ into residue classes
and replacing each repeated word by a suitable power,
we may assume that all words $v$ have length $P$.

By periodicity of the partial quotients, the recurrence
for the convergent denominators over $P$ successive
steps is given, beyond the preperiod, by a fixed
integer matrix for each position within the period.
These matrices have the same eigenvalues, since their
factors are cyclic permutations of one another.
As $P$ is even, their determinant is $1$, and their
eigenvalues are $\lambda>1$ and $\lambda^{-1}$.
It follows that, for each fixed $i$, the denominator
$q_{i+mP}$ is eventually of the form
\[
 \alpha_i\lambda^m+\beta_i\lambda^{-m}.
\]

Consider the integer represented by $uv^mw$.
The digits of the suffix $w$ occupy fixed positions
and hence contribute a constant.
The positions of the digits of the prefix $u$ increase
by $P$ each time we add another copy of $v$.
Their contribution is therefore eventually a linear
combination of $\lambda^m$ and $\lambda^{-m}$.

To calculate the contribution of the repeated word $v$,
number its copies from right to left, starting at zero.
The $j$-th copy occupies the positions
$|w|+jP,\ldots,|w|+(j+1)P-1$.
Its contribution, once these positions are beyond the
preperiod, is of the form
\[
 c\lambda^j+d\lambda^{-j},
\]
where $c$ and $d$ depend on $v$ and $|w|$, but not on $j$.
Summing over the copies of $v$ gives two geometric sums.
The finitely many initial copies affected by the
preperiod contribute a constant.
Consequently, the integer represented by $uv^mw$
is eventually of the form
\[
 c_1\lambda^m+c_2\lambda^{-m}+c_3.
\]

It remains to put the integers represented by the
different languages $uv^*w$ in increasing order.
Since $|v|=P$, each infinite family contains precisely
one word of length in $[mP,(m+1)P)$ for all sufficiently
large $m$.
Indexing the words by these length intervals only shifts
the exponent by a constant and hence preserves the
above form.
Moreover, every integer with a shorter canonical
representation is smaller than every integer with a
longer one.

Within each length interval, we therefore have to order
a fixed finite number of integers, each of the form
$c_1\lambda^m+c_2\lambda^{-m}+c_3$.
The difference of any two such expressions is again
of this form, so it either vanishes identically or
eventually has constant sign.
Thus the relative order and coincidences of these
integers stabilize as $m$ increases.
After removing duplicates (which necessarily have the
same label), we obtain an eventually periodic interleaving
of, say, $s$ sequences, each with a fixed label.
In particular, the sequence of labels is eventually periodic.

Each of these sequences satisfies the linear recurrence
with characteristic polynomial
\[
 p(X)=(X-1)(X^2-(\lambda+\lambda^{-1})X+1).
\]
Since $\lambda+\lambda^{-1}$ is the trace of an integer
matrix, we have $p(X)\in\Z[X]$.
The interleaving satisfies the recurrence with
characteristic polynomial $p(X^s)$: the recurrence
with polynomial $p(X)$ applies separately to each of
the $s$ residue classes of indices (cf.~\cite{Smits}).
Hence the increasing enumeration of $A$ eventually
satisfies a linear recurrence with integer coefficients.
\end{proof}

By the Denjoy--Koksma inequality and Ostrowski
numeration, $S_n=O(\log n)$ for quadratic $\xi$.
Since the number of records up to $N$ equals the
range of the walk up to $N$, it is also $O(\log N)$.
The walk has infinitely many records, since by Kesten's
theorem it cannot be bounded on both sides, as observed in
Section~\ref{sec:arithmetic}.

Suppose now that the records are automatic and that
$\gamma\in\Q(\xi)$. At a record time $n$ we have
\[
 \operatorname{sign}(S_n)=S_n-S_{n-1}=u(n-1).
\]
By Corollary~\ref{cor:sign}, the sequence $u(n-1)$ is
automatic (it is the increment sequence for the offset
$\gamma-2\xi$, evaluated at $n$).
Thus the positive and negative record times form a
partition of the records into two automatic subsets.
By sparsity of the records, the second assertion of
Proposition~\ref{prop:sparse} applies to this partition
and shows that the signs of the record heights are
eventually periodic.

In particular, automaticity of the homogeneous records
implies an affirmative answer to the recurrence problem
of Arias de Reyna and van de Lune in the sense described
above, and also eventual periodicity of the signs.
Pure periodicity fails for the homogeneous walk with
$\xi=[0;3,1,\overline{2}]$. Indeed, $S_1=1$, but
$q_{2i}$ is even for $i\geq1$ and $q_{2i+1}$ is odd.
By Ying and Zheng's criterion \cite{YZ}, the walk is
bounded from above and unbounded from below, so all
sufficiently late records are negative.

\section{Open questions}

\textbf{An arithmetic criterion.}
Theorem~\ref{thm:offsetdichotomy} determines the offsets
giving one-sided boundedness whenever the eventual
renormalization cycle has no even first partial quotient.
For the remaining quadratic irrationals there are infinitely
many cosets of such offsets. Can we characterize them
arithmetically in terms of the continued fraction of
$\xi$?

\textbf{Counting the zeros.}
Avila et al.\ \cite[Theorem~3.1]{ADDS} obtained
pointwise asymptotics for returns to zero under
a zero-drift condition.
Can we use our weighted automata to determine
the asymptotic behaviour of
\[
 \#\{0\leq n<N:S_n(\xi,\gamma)=0\}
\]
for every quadratic irrational $\xi$ and every
$\gamma\in\Q(\xi)$, including offsets with
nonzero renormalization drift?

\textbf{Records with an offset.} In \cite{BF} we asked whether
the records of walks with a rational offset are automatic. In
view of our results on the zeros, we may ask more generally:
are the records $\xi$-Ostrowski automatic for every quadratic
irrational $\xi$ and every $\gamma\in\Q(\xi)$?

\end{document}